\documentclass[a4paper,12pt]{article}
\usepackage{hyperref}
\hypersetup{
    colorlinks=true,
    linktoc=all,
    linkcolor=red,     
    citecolor=blue,     
}
\usepackage{graphicx}
\usepackage{amsmath,amssymb,amsfonts,amsthm,graphics,enumitem}
\usepackage{latexsym, bm}
\usepackage{multicol}
\usepackage{indentfirst}

\usepackage{setspace}
\newtheorem{theorem}{Theorem}[section]
\newtheorem{lemma}{Lemma}[section]

\newtheorem{corollary}{Corollary}[section]

\newtheorem{definition}{Definition}[section]
\newtheorem{problem}{Problem}[section]

\newcommand{\ignore}[1]{}

\begin{document}
\noindent
\begin{spacing}{1}

\title {Rainbow panconnectivity in graph collections under edge-size and spectral conditions}
\date{}

\author{
Xiaoxue Zhang$^1$
\hspace{2.5cm}
Lihua You$^{1,2}$
}

\maketitle
\footnotetext[1]{School of Mathematical Sciences, South China Normal University, Guangzhou, 510631, P. R. China.}
\footnotetext[2]{Key Laboratory of Mathematical Foundation and Computation in Nonlinear Sciences of Guangdong Higher Education Institutes, South China Normal University.}
\footnotetext[3]{Corresponding author: Lihua You. E-mail: {\tt zhang\_xx1209@163.com} (X. Zhang), {\tt ylhua@scnu.edu.cn} (L. You).}

\begin{abstract}
Let $\mathbf{G}=\{G_1,\dots,G_{n-1}\}$ be a collection of not necessarily distinct graphs of order $n$ on the same vertex set $V$. A path $P$ with $V(P)\subseteq V$ is called \emph{rainbow} in $\mathbf{G}$, if there exists an injection $\phi\colon E(P)\to [n-1]$ such that $e\in E(G_{\phi(e)})$ for each $e\in E(P)$. For every pair of vertices $x,y\in V$, if there exists a rainbow Hamiltonian path joining $x$ and $y$ in $\mathbf{G}$, then we say $\mathbf{G}$ is \emph{rainbow Hamiltonian connected}; if there exists a rainbow path of $\ell$ vertices joining $x$ and $y$ in $\mathbf{G}$ for every integer $\ell\in \left[d_{\mathbf{G}}(x,y)+1, n\right]$, then we say $\mathbf{G}$ is \emph{rainbow panconnected}, where $d_{\mathbf{G}}(x,y)$ is the length of a shortest rainbow path between $x$ and $y$ in $\mathbf{G}$.
In this paper, we show that if $n\ge 3$ and $e(G_i)\ge \binom{n-1}{2}+2$ for each $i\in[n-1]$, then $\mathbf{G}$ is rainbow panconnected unless $G_1=G_2=\dots=G_{n-1}\cong K_2\vee (K_{n-3}\cup K_1)$ with $n\ge 4$, or $G_1=G_2=\dots=G_5\cong K_3\vee 3K_1$ with $n=6$. As corollaries, we obtain spectral conditions for $\mathbf{G}$ to be rainbow panconnected, as well as edge-size and spectral conditions for $\mathbf{G}$ to be rainbow Hamiltonian connected.

\noindent
{\bf Keywords:} \ Rainbow path; Rainbow panconnectivity; Rainbow Hamiltonian connectivity

\noindent
{\bf MSC:} 05C38, 05C50
\end{abstract}

\section{Introduction}

\subsection{(Rainbow) Hamiltonian paths, (Rainbow) Hamiltonian connectivity and (Rainbow) panconnectivity}

A \emph{Hamiltonian path} in a graph $G$ is a path that visits every vertex of $G$ exactly once. In 1961, Ore \cite{Ore} established a sufficient condition in terms of edge size for a graph to contain a Hamiltonian path, see Theorem \ref{thm1-1}. In 1987, Stanley \cite{Stanley} established a relation between the spectral radius and the edge size of a graph, which is stated as Theorem \ref{thm1-2}.
In 2010, Fiedler and Nikiforov \cite{Fiedler} gave a condition on the spectral radius of a graph for the existence of a Hamiltonian path by applying Theorems \ref{thm1-1} and \ref{thm1-2}.

\begin{theorem}[\upshape\cite{Ore}]\label{thm1-1}
Let $G$ be a graph of order $n\ge 2$. If $e(G)\ge \binom{n-1}{2}$, then $G$ contains a Hamiltonian path unless $G\cong K_{n-1}\cup K_1$ or $G\cong K_{1,3}$.
\end{theorem}

\begin{theorem}[\upshape\cite{Stanley}]\label{thm1-2}
For any graph $G$ of order $n$, we have $\rho^2(G)+\rho(G)\le2e(G)$, with equality if and only if $e(G)=\binom{k}{2}$ and $G\cong K_k\cup (n-k)K_1$ for some positive integer $k$.
\end{theorem}

\begin{theorem}[\upshape\cite{Fiedler}]\label{thm1-3}
Let $G$ be a graph of order $n\ge 2$. If $\rho(G)\ge n-2$, then $G$ contains a Hamiltonian path unless $G\cong K_{n-1}\cup K_1$.
\end{theorem}

The above results only guarantee the existence of a Hamiltonian path. A stronger property is Hamiltonian connectivity: a graph is \emph{Hamiltonian connected} if there exists a Hamiltonian path between every pair of distinct vertices. In 1963, Ore \cite{Ore1963} further provided an edge-size condition for Hamiltonian connectivity. In 2013, Yu and Fan \cite{Yu} obtained a spectral condition for Hamiltonian connectivity by applying Theorem \ref{thm1-2}.

\begin{theorem}[\upshape\cite{Ore1963}]\label{thm1-4}
Let $G$ be a graph of order $n\ge 3$. If $e(G)\ge \binom{n-1}{2}+2$, then $G$ is Hamiltonian connected unless $G\cong K_2\vee (K_{n-3}\cup K_1)$ with $n\ge 4$ or $G\cong K_3\vee 3K_1$.
\end{theorem}

\begin{theorem}[\upshape\cite{Yu}]\label{thm1-5}
Let $G$ be a graph of order $n$. If $\rho(G)> -\frac{1}{2} + \sqrt{\left(n-\frac{3}{2}\right)^2 +2}$, then $G$ is Hamiltonian connected unless $G\cong K_2\vee (K_{n-3}\cup K_1)$.
\end{theorem}

An even stronger property is panconnectivity: a graph $G$ is said to be \emph{panconnected}, if for every pair of vertices $x,y\in V(G)$, there exists an $x$-$y$ path of $\ell$ vertices in $G$ for every integer $\ell\in \left[d_{G}(x,y)+1, n\right]$. The edge-size condition that guarantees a graph is panconnected was given by Williamson \cite{Williamson}.

\begin{theorem}[\upshape\cite{Williamson}]\label{thm1-7}
Let $G$ be a graph of order $n\ge 4$. If $e(G)\ge \binom{n-1}{2}+3$, then $G$ is panconnected.
\end{theorem}

In recent years, the existence of rainbow subgraphs in graph collections has become a popular research topic. Let $\mathbf{G}=\{G_1,\dots,G_s\}$ be a collection of not necessarily distinct graphs on the same vertex set $V$. For a graph $H$ with $V(H)\subseteq V$ and $|E(H)|\leq s$, if there exists an injection $\phi\colon E(H)\to [s]$ such that $e\in E(G_{\phi(e)})$ for each $e\in E(H)$, in other words, each edge of $H$ comes from a distinct graph $G_i$ with $i\in[s]$, then we say that $H$ is \emph{rainbow} in $\mathbf{G}$.
For every pair of vertices $x,y\in V$, if there exists a rainbow Hamiltonian path joining $x$ and $y$ in $\mathbf{G}$, then we say $\mathbf{G}$ is \emph{rainbow Hamiltonian connected}; if there exists a rainbow path of $\ell$ vertices joining $x$ and $y$ in $\mathbf{G}$ for every integer $\ell\in \left[d_{\mathbf{G}}(x,y)+1, |V|\right]$, then we say $\mathbf{G}$ is \emph{rainbow panconnected}, where $d_{\mathbf{G}}(x,y)$ is the length of a shortest rainbow path between $x$ and $y$ in $\mathbf{G}$.

Many classical theorems have been investigated in the context of graph collections, yielding their rainbow versions.
For example, Aharoni, DeVos, Gonz\'{a}lez Hermosillo de la Maza, Montejano and \v{S}\'{a}mal \cite{Aharoni} extended Mantel's theorem from a single graph to a collection of graphs, Joos and Kim \cite{Joos} proved a rainbow version of Dirac's theorem and so on.
More work on graph collections is already available, including general graph collections \cite{Cheng2026,Cheng,Guo,Guo2026,He,Joos,Li2023,Li2024,LiandWang,MaandZhang,Sun,You,Zhang2026,Zhangandyou,Zhang}, bipartite graph collections \cite{Bradshaw,Chen,Chen2026,He2026,Hu,Ma,You2026}, directed graph collections \cite{Babinski,Chakraborti,Cheng26,Gerbner,Li2025}, hypergraph collections \cite{Cheng2023,Cheng2025,Gao2022,Lu2022,Lu2021} and so on. For more results, we refer the readers to the survey \cite{SunandWang}.

In 2024, He, Li and Feng \cite{He} investigated the spectral conditions for a collection of graphs that guarantee the existence of a rainbow Hamiltonian path and obtained the following result: For $n\ge 4$, if $\mathbf{G}=\{G_1,G_2,\dots,G_{n-1}\}$ is a collection of graphs of order $n$ on the same vertex set satisfying $\rho(G_i)\ge n-2$ for each $i\in[n-1]$, then $\mathbf{G}$ admits a rainbow Hamiltonian path, unless $G_1=G_2=\dots=G_{n-1}\cong K_{n-1}\cup K_1$. In fact, the conclusion holds trivially for $n=2,3$ by direct check. This result can be regarded as a generalization of Theorem \ref{thm1-3}, since it reduces to Theorem \ref{thm1-3} when $G_1=\dots=G_{n-1}$.
Recently, Zhang and You \cite{Zhangandyou} generalized Theorem \ref{thm1-1} to graph collections and obtained its rainbow version: Let $n\ge 2$ and $\mathbf{G}=\{G_1,\dots,G_{n-1}\}$ be a collection of not necessarily distinct graphs of order $n$ on the same vertex set $V$. If $e(G_i)\ge \binom{n-1}{2}$ for each $i\in [n-1]$, then $\mathbf{G}$ contains a rainbow Hamiltonian path unless $G_1=G_2=\dots=G_{n-1}\cong K_{n-1}\cup K_1$, or $G_1=G_2=G_3\cong K_{1,3}$ with $n=4$.

Based on these facts, it is natural to ask whether the edge-size and spectral conditions for Hamiltonian connectivity and panconnectivity can also be extended from graphs to graph collections.

\subsection{Main results}

In fact, more precisely, the exceptional graphs in Theorem \ref{thm1-5} occur only when $n\in\{4,5\}$. Using the technique of equitable quotient matrix \cite{Brouwer,You2019}, we obtain the following result.

\begin{theorem}\label{thm1-6}
Let $G$ be a graph of order $n\ge 3$. If $\rho(G)> -\frac{1}{2}+\sqrt{\left(n-\frac{3}{2}\right)^2 +2}$, then $G$ is Hamiltonian connected unless $G\cong K_2\vee (K_{n-3}\cup K_1)$ with $n\in\{4,5\}$.
\end{theorem}

In 1971, Bondy \cite{Bondy1971} posed a meta-conjecture: Almost any nontrivial condition on a graph that implies Hamiltonicity also implies pancyclicity, with at most a small family of exceptional graphs. Motivated by this, a natural question arises: what conditions guarantee that a Hamiltonian connected graph is also panconnected? In this paper, we provide an edge-size condition.

\begin{theorem}\label{thm1-8}
Let $G$ be a graph of order $n\ge 3$ with $e(G)\ge \binom{n-1}{2}+2$. Then $G$ is Hamiltonian connected if and only if $G$ is panconnected.
\end{theorem}

By Theorems \ref{thm1-4}, \ref{thm1-6} and \ref{thm1-8}, we immediately obtain the following results on panconnectivity.

\begin{theorem}\label{thm1-9}
Let $G$ be a graph of order $n\ge 3$.
\begin{enumerate}[label=(\roman*), font=\upshape, itemsep=2pt, align=left, leftmargin=1em]
 \item If $e(G)\ge \binom{n-1}{2}+2$, then $G$ is panconnected unless $G\cong K_2\vee (K_{n-3}\cup K_1)$ with $n\ge 4$ or $G\cong K_3\vee 3K_1$.
 \item If $\rho(G)> -\frac{1}{2}+\sqrt{\left(n-\frac{3}{2}\right)^2 +2}$, then $G$ is panconnected unless $G\cong K_2\vee (K_{n-3}\cup K_1)$ with $n\in\{4,5\}$.
\end{enumerate}
\end{theorem}

In this paper, we generalize Theorems \ref{thm1-4}, \ref{thm1-6} and \ref{thm1-9} from graphs to graph collections and obtain their rainbow versions.

\begin{theorem}\label{thm1-10}
Let $n\ge 3$ and $\mathbf{G}=\{G_1,\dots,G_{n-1}\}$ be a collection of not necessarily distinct graphs of order $n$ on the same vertex set $V$. If $e(G_i)\ge \binom{n-1}{2}+2$ for each $i\in [n-1]$, then one of the following statements holds:
\begin{enumerate}[label=(\roman*), font=\upshape, itemsep=2pt, align=left, leftmargin=1em]
 \item $\mathbf{G}$ is rainbow panconnected;
 \item $n\ge 4$ and $G_1=G_2=\dots=G_{n-1}\cong K_2\vee (K_{n-3}\cup K_1)$;
 \item $n=6$ and $G_1=G_2=\dots=G_{5}\cong K_3\vee 3K_1$.
\end{enumerate}
\end{theorem}

Note that rainbow panconnectivity implies rainbow Hamiltonian connectivity, and the following corollary follows immediately from Theorem \ref{thm1-2} and Theorem \ref{thm1-10}, together with \eqref{1} and \eqref{2} in the proof of Theorem \ref{thm1-6}.

\begin{corollary}\label{cor1-1}
Let $n\ge 3$ and $\mathbf{G}=\{G_1,\dots,G_{n-1}\}$ be a collection of not necessarily distinct graphs of order $n$ on the same vertex set $V$.
\begin{enumerate}[label=(\roman*), font=\upshape, itemsep=2pt, align=left, leftmargin=1em]
\item If $e(G_i)\ge \binom{n-1}{2}+2$ for each $i\in [n-1]$, then $\mathbf{G}$ is rainbow Hamiltonian connected unless $G_1=G_2=\dots=G_{n-1}\cong K_2\vee (K_{n-3}\cup K_1)$ with $n\ge 4$, or $G_1=G_2=\dots=G_5\cong K_3\vee 3K_1$ with $n=6$.

\item If $\rho(G_i)> -\frac{1}{2}+\sqrt{\left(n-\frac{3}{2}\right)^2 +2}$ for each $i\in [n-1]$, then
    \begin{enumerate}[label=(\alph*), font=\upshape, itemsep=2pt, align=left, leftmargin=*, labelsep=3pt]
    \item $\mathbf{G}$ is rainbow panconnected unless $G_1=G_2=\dots=G_{n-1}\cong K_2\vee (K_{n-3}\cup K_1)$ with $n\in\{4,5\}$.
    \item $\mathbf{G}$ is rainbow Hamiltonian connected unless $G_1=G_2=\dots=G_{n-1}\cong K_2\vee (K_{n-3}\cup K_1)$ with $n\in\{4,5\}$.
    \end{enumerate}
\end{enumerate}
\end{corollary}

\subsection{Notation and organization}
Here, we introduce some basic notation and concepts in graph theory. All graphs considered in this paper are simple, finite and undirected.
Let $G=(V(G),E(G))$ be a simple graph with vertex set $V(G)$ and edge set $E(G)$, where $|E(G)|=e(G)$. The \emph{adjacency matrix} $A(G)=(a_{uv})_{u,v\in V(G)}$ of $G$ is a $|V(G)|\times |V(G)|$ matrix, where $a_{uv}=1$ if $uv\in E(G)$, and $a_{uv}=0$ otherwise. The maximum of the moduli of the eigenvalues of $A(G)$ is called the \emph{spectral radius} of $G$ and denoted by $\rho(G)$. A \emph{matching} in $G$ is a set of pairwise disjoint edges.

For $u\in V(G)$, the set of neighbours of $u$ in $G$ is denoted by $N_{G}(u)$, and $d_{G}(u)=|N_{G}(u)|$ is the \emph{degree} of $u$ in $G$.
For $u,v\in V(G)$, a \emph{$u$-$v$ path} in $G$ denotes a path starting at $u$ and ending at $v$. The \emph{distance} between $u$ and $v$ is the length of a shortest $u$-$v$ path in $G$, and is denoted by $d_G(u,v)$.
A graph $H$ is a \emph{subgraph} of a graph $G$, denoted by $H \subseteq G$,
if $V(H)\subseteq V(G)$ and $E(H)\subseteq E(G)$. We call $H$ a \emph{proper subgraph} of $G$, denoted by $H \subsetneq G$, if $H\subseteq G$ and $H \neq G$.
The \emph{union} of two graphs $G$ and $H$ is the graph $G\cup H$ with vertex set $V(G)\cup V(H)$ and edge set $E(G)\cup E(H)$. For two vertex-disjoint graphs $G$ and $H$, the \emph{join} of $G$ and $H$ is obtained from $G\cup H$ by joining each vertex of $G$ to each vertex of $H$, denoted by $G\vee H$.

For positive integers $n$ and $a\le b$, let $[n]=\{1,2,\dots,n\}$ and $[a,b]=\{a,a+1,\dots,b\}$. For a path $P=u_1u_2\cdots u_k$, we denote the subpath of $P$ between $u_i$ and $u_j$ by $u_iPu_j$, where $i,j\in[k]$. The edges $u_1u_2,u_{k-1}u_k$ are called the \emph{end edges} of $P$, and the remaining edges of $P$ are called its \emph{internal edges}. For any terminology and notation that are not explicitly defined, we refer the reader to \cite{Bondy}.

The rest of this paper is organized as follows. In Section 2, we present the proof of Theorems \ref{thm1-6} and \ref{thm1-8}. In Section 3, we prove Theorem \ref{thm1-10}. In Section 4, we conclude this paper and propose problems for further research.

\section{Proof of Theorems \ref{thm1-6} and \ref{thm1-8}}
In this section, we prove Theorems \ref{thm1-6} and \ref{thm1-8}. We use the technique of equitable quotient matrix in the proof of Theorem \ref{thm1-6}.
The equitable quotient matrix is a well-known concept, and it is often used to reduce the spectral radius computation of a high-order matrix to a smaller matrix.

\begin{definition}[\upshape\cite{Brouwer}]\label{df}
Let $M$ be a complex matrix of order $n$ described in the following block form
\[
M=
\begin{pmatrix}
M_{11} & \cdots & M_{1t}\\
\vdots & \ddots & \vdots\\
M_{t1} & \cdots & M_{tt}
\end{pmatrix},
\]
where the blocks $M_{ij}$ are $n_i\times n_j$ matrices for any $1\le i,j\le t$ and $n=n_1+\cdots+n_t$. For $1\le i,j\le t$, let $b_{ij}$ denote the average row sum of $M_{ij}$, i.e., $b_{ij}$ is the sum of all entries in $M_{ij}$ divided by the number of rows. Then $B(M)=(b_{ij})$ (or simply $B$) is called the quotient matrix of $M$. If, in addition, for each pair $i,j$, $M_{ij}$ has a constant row sum, i.e., $M_{ij}\vec{e}_{n_j}=b_{ij}\vec{e}_{n_i}$, then $B$ is called the equitable quotient matrix of $M$, where $\vec{e}_k=(1,1,\dots,1)^T\in\mathcal{C}^k$, and $\mathcal{C}$ denotes the field of complex numbers.
\end{definition}

\begin{lemma}[\upshape\cite{You2019}]\label{le1}
Let $B$ be the equitable quotient matrix of $M$ as defined in Definition \ref{df}, and $M$ be a nonnegative matrix. Then $\rho(B)=\rho(M)$.
\end{lemma}

Now we give the proofs of Theorems \ref{thm1-6} and \ref{thm1-8}.

\begin{proof}[\noindent\textbf{Proof of Theorem \ref{thm1-6}}]
By Theorem \ref{thm1-2}, $\rho(G)\le -\frac{1}{2}+\sqrt{2e(G)+\frac{1}{4}}$. Combined with $\rho(G)> -\frac{1}{2}+\sqrt{\left(n-\frac{3}{2}\right)^2 +2}$, we have $e(G)\ge \binom{n-1}{2}+2$ by direct calculation. It follows from Theorem \ref{thm1-4} that $G$ is Hamiltonian connected unless $G\cong K_2\vee (K_{n-3}\cup K_1)$ with $n\ge 4$ or $G\cong K_3\vee 3K_1$. Now we show
\begin{equation}\label{1}
\rho(K_2\vee (K_{n-3}\cup K_1))
\begin{cases}
> -\frac{1}{2}+\sqrt{\left(n-\frac{3}{2}\right)^2 +2}, & \text{for } n\in\{4,5\},\\
< -\frac{1}{2}+\sqrt{\left(n-\frac{3}{2}\right)^2 +2}, & \text{for } n\ge 6,
\end{cases}
\end{equation}
and
\begin{equation}\label{2}
\rho(K_3\vee 3K_1)<-\frac{1}{2}+\sqrt{\left(6-\frac{3}{2}\right)^2 +2}.
\end{equation}

We first show that \eqref{2} holds. For $K_3\vee 3K_1$, we consider the equitable partition $V(K_3\vee 3K_1)=V(K_3)\cup V(3K_1)$, and the equitable quotient matrix of $A(K_3\vee 3K_1)$ is
\[B_1=
\begin{pmatrix}
2 & 3 \\
3 & 0
\end{pmatrix}.
\]
By Lemma \ref{le1}, $\rho(K_3\vee 3K_1)=\rho(B_1)=1+\sqrt{10}<-\frac{1}{2}+\sqrt{\left(6-\frac{3}{2}\right)^2 +2}=\frac{\sqrt{89}-1}{2}$, and thus \eqref{2} holds.

Next, we show that \eqref{1} holds. For $K_2\vee (K_{n-3}\cup K_1)$, we consider the equitable partition $V(K_2\vee (K_{n-3}\cup K_1))=V(K_1)\cup V(K_2)\cup V(K_{n-3})$, and the equitable quotient matrix of $A(K_2\vee (K_{n-3}\cup K_1))$ is
\[B_2=
\begin{pmatrix}
0 & 2 & 0\\
1 & 1 & n-3\\
0 & 2 & n-4
\end{pmatrix}.
\]
By direct calculation, the characteristic polynomial of $B_2$ is $f(x)=x^3-(n-3)x^2-nx+2n-8=(x-(n-2))(x^2+x-2)-4$. Thus $\rho(K_2\vee (K_{n-3}\cup K_1))$ is the largest root of $f(x)=0$.

Since $K_2\vee (K_{n-3}\cup K_1)$ is connected and $K_{n-1}$ is a proper subgraph of $K_2\vee (K_{n-3}\cup K_1)$, we have $\rho(K_2\vee (K_{n-3}\cup K_1))>\rho(K_{n-1})=n-2$. On the other hand, for $x\ge n-2\ge 2$, both $x-(n-2)$ and $x^2+x-2$ are nonnegative and strictly increasing. Thus $f(x)$ is strictly increasing on $[n-2,\infty)$.

Let $-\frac{1}{2}+\sqrt{\left(n-\frac{3}{2}\right)^2 +2}=a_n$. Then $a_n^2+a_n-2=(n-1)(n-2)$, and thus $(a_n-(n-2))(a_n+n-1)=2$, which implies $a_n-(n-2)=\frac{2}{a_n+n-1}$. Together with $a_n^2+a_n-2=(n-1)(n-2)$, we have
\begin{equation}\label{3}
f(a_n)=\frac{2(n-1)(n-2)}{a_n+n-1}-4=\frac{2((n-1)(n-4)-2a_n)}{a_n+n-1}.
\end{equation}
Since $a_n^2+a_n=n^2-3n+4$, $(n-2)^2+n-2=n^2-3n+2$ and $(n-1)^2+n-1=n^2-n$, we have $n-2<a_n<n-1$ for $n\ge4$.

If $n\in\{4,5\}$, then $f(a_n)<0$ by \eqref{3}. Since $f(x)$ is strictly increasing on $[n-2,\infty)$, we have $\rho(K_2\vee (K_{n-3}\cup K_1))>a_n$.
If $n\ge 6$, then $(n-1)(n-4)\ge 2(n-1)>2a_n$ as $a_n<n-1$, and thus $f(a_n)>0$ by \eqref{3}. Since $f(x)$ is strictly increasing on $[n-2,\infty)$ and $a_n>n-2$, we have $\rho(K_2\vee (K_{n-3}\cup K_1))<a_n$. Therefore, \eqref{1} holds.

Since $\rho(G)> -\frac{1}{2}+\sqrt{\left(n-\frac{3}{2}\right)^2 +2}$, by \eqref{1} and \eqref{2}, we have that $G$ is Hamiltonian connected unless $G\cong K_2\vee (K_{n-3}\cup K_1)$ with $n\in\{4,5\}$. The proof is completed.
\end{proof}

\begin{proof}[\noindent\textbf{Proof of Theorem \ref{thm1-8}}]
If $G$ is panconnected, then it is easy to see that $G$ is Hamiltonian connected.

If $G$ is Hamiltonian connected, then we show that $G$ is panconnected by the following argument. Clearly, the case $n=3$ is trivial, and we only consider $n\ge 4$.

We first claim that if $G$ contains an $x$-$y$ path of $\ell\ge 4$ vertices, then $G$ contains an $x$-$y$ path of $\ell-1$ vertices. Let $P=v_1v_2\cdots v_{\ell}$, where $v_1=x$ and $v_{\ell}=y$. For contradiction, suppose that there is no $x$-$y$ path of $\ell-1$ vertices in $G$. Then $v_iv_{i+2}\notin E(G)$ for each $i\in[\ell-2]$. Moreover, for each $w\in V(G)\setminus V(P)$, $v_1w\notin E(G)$ or $v_4w\notin E(G)$, otherwise $v_1wv_4Pv_{\ell}$ is an $x$-$y$ path of $\ell-1$ vertices in $G$, a contradiction. Thus $e(G)\le \binom{n}{2}-(\ell-2)-(n-\ell)=\binom{n-1}{2}+1$, a contradiction.

Since $G$ is Hamiltonian connected, for every pair of distinct vertices $x,y\in V(G)$, $G$ contains an $x$-$y$ path of $n$ vertices. It follows that $G$ contains an $x$-$y$ path of $\ell$ vertices for each $\ell\in\{3,4,\dots,n-1\}$ by the above argument, which implies $d_{G}(x,y)\le 2$. Clearly, $xy$ is a path of two vertices if $d_{G}(x,y)=1$. Thus there exists an $x$-$y$ path of $\ell$ vertices in $G$ for every integer $\ell\in \left[d_{G}(x,y)+1, n\right]$, say, $G$ is panconnected.
\end{proof}
\section{Proof of Theorem \ref{thm1-10} }
This section will be dedicated to proving Theorem \ref{thm1-10}. If $n=3$, then (i) holds trivially, and thus it suffices to consider $n\ge 4$. We first present several auxiliary results that will be used later.

\begin{theorem}[\upshape\cite{Hall}]\label{thm2-1}
Let $B$ be a bipartite graph with bipartition $(X,Y)$. There is a matching which covers every vertex in $X$ if and only if $|N_B(S)|\ge |S|$ for all $S\subseteq X$.
\end{theorem}

Now we introduce some notation. Let $n\ge 4$ and $\mathbf{G}$ be as defined in Theorem \ref{thm1-10} with $e(G_i)\ge \binom{n-1}{2}+2$ for each $i\in [n-1]$. Let $G=\bigcup\limits_{i=1}^{n-1} G_i$ be a simple graph with $V(G)=V$ and $E(G)=\bigcup\limits_{i=1}^{n-1}E(G_i)$, and let $E(\overline{G})=E(K_n)\setminus E(G)=\bigcap\limits_{i=1}^{n-1} E(\overline{G_i})$ with $e(\overline{G})=m$. Then $e(G)\ge \binom{n-1}{2}+2$ and $m=e(K_n)-e(G)\le n-3$.

For $x,y\in V$ and $3\le\ell\le n$, let $\mathcal{P}_{x,y}^\ell(G)$ be the set of all $x$-$y$ paths of $\ell$ vertices in $G$ with $|\mathcal{P}_{x,y}^\ell(G)|=N_{x,y}^\ell$. For an edge $e\in E(G)$, let $N_{x,y}^\ell(e)=|\{P\in\mathcal{P}_{x,y}^\ell(G):e\in E(P)\}|$.

\begin{lemma}\label{lem2-1}
Suppose $N_{x,y}^\ell>0$. Then $N_{x,y}^\ell(e)\le \frac{2N_{x,y}^\ell}{n-2-m}$ for every $e\in E(G)$.
\end{lemma}
\begin{proof}
Clearly, $n-2-m\ge 1$ as $m\le n-3$.
If $n-2-m\le 2$, then the result follows since $N_{x,y}^\ell(e)\le N_{x,y}^\ell$. We now assume that $n-2-m\ge 3$.

Fix $e\in E(G)$, the number of $x$-$y$ paths of $\ell$ vertices not containing $e$ in $G$ is $N_{x,y}^\ell-N_{x,y}^\ell(e)$. In the following, we give a lower bound for $N_{x,y}^\ell-N_{x,y}^\ell(e)$ in terms of $N_{x,y}^\ell(e)$.

Firstly, for any $P\in\mathcal{P}_{x,y}^\ell(G)$ containing $e$, where
$P=z_1z_2z_3\cdots z_\ell$, $z_1=x$, $z_\ell=y$ and $e=z_jz_{j+1}$ for $j\in[\ell-1]$, we define two types of path-switching operations as follows.

\vspace{6pt}
\noindent\textbf{Operation I:} The vertex set $V(P)$ remains unchanged. For each $k\in[\ell-1]$ and $|k-j|\ge 2$, delete $z_jz_{j+1}$, $z_kz_{k+1}$, and add $z_jz_k$, $z_{j+1}z_{k+1}$.
\vspace{6pt}

\vspace{6pt}
\noindent\textbf{Operation II:} Replace $z_j$ or $z_{j+1}$ with a vertex in $V\setminus V(P)$. For each $w\in V\setminus V(P)$, delete $z_{t-1}z_t$, $z_tz_{t+1}$, and add $z_{t-1}w$, $wz_{t+1}$, where $t\in\{j,j+1\}$.
\vspace{6pt}

Secondly, we prove that for any $P\in\mathcal{P}_{x,y}^\ell(G)$ with $e\in E(P)$, there exist at least $n-4-m$ path-switching operations by Operation I or II such that each operation yields an $x$-$y$ path of $\ell$ vertices in $G$ that does not contain the edge $e$.

For Operation I, if the two added new edges $z_jz_k,z_{j+1}z_{k+1}\in E(G)$, then the result is the $x$-$y$ path $z_1Pz_az_bPz_{a+1}z_{b+1}Pz_\ell\in \mathcal{P}_{x,y}^\ell(G)$, which does not contain $e$, where $a=\min\{j,k\}$ and $b=\max\{j,k\}$. For Operation II, if the two added new edges $z_{t-1}w,wz_{t+1}\in E(G)$, the result is the $x$-$y$ path $z_1Pz_{t-1}wz_{t+1}Pz_\ell\in \mathcal{P}_{x,y}^\ell(G)$ avoiding $e$.

If $e$ is the end edge of $P$, then Operation I yields $\ell-3$ possible path-switching operations and Operation II yields $|V\setminus V(P)|=n-\ell$ possible path-switching operations, and thus there exist $(\ell-3)+(n-\ell)=n-3$ possible path-switching operations.

If $e$ is the internal edge of $P$, then Operation I yields $\ell-4$ possible path-switching operations and Operation II yields $2(n-\ell)$ possible path-switching operations, and thus there exist $(\ell-4)+(2n-2\ell)=2n-\ell-4\ge n-4$ possible path-switching operations.

Combining the above arguments, there exist at least $n-4$ possible path-switching operations.

Note that all edges added by these operations are pairwise distinct, which implies each edge in $E(\overline{G})$ can invalidate at most one path-switching operation. It follows that $P$ admits at least $n-4-m$ path-switching operations satisfying the requirement.

Thirdly, we prove that any $P'\in\mathcal{P}_{x,y}^\ell(G)$ with $e\notin E(P')$ can be obtained from at most two $x$-$y$ paths of $\ell$ vertices containing $e$ by path-switching operations I and II. Without loss of generality, assume that $P'=u_1u_2u_3\cdots u_\ell$, where $u_1=x$ and $u_\ell=y$.

If neither endpoint of $e$ lies in $V(P')$, then $P'$ cannot be obtained by any of the path-switching operations I or II.

If both endpoints of $e$ lie in $V(P')$, then we write $e=u_iu_j$, where $1\le i< j-1\le \ell-1$. Thus either $P'$ is obtained by Operation I, or it cannot be obtained by any of the path-switching operations I or II. Assume that $P'$ arises from Operation I. Then $P'$ can be obtained via Operation I from $P''=P'-\{u_iu_{i+1},u_ju_{j+1}\}+\{u_iu_j,u_{i+1}u_{j+1}\}$ or $P'''=P'-\{u_{i-1}u_{i},u_{j-1}u_j\}+\{u_{i-1}u_{j-1},u_iu_j\}$, and at least one of $P''$ and $P'''$ exists in $G$ by our assumption.


If exactly one endpoint of $e$ lies in $V(P')$, then either $P'$ is obtained by Operation II, or it cannot be obtained by any of the path-switching operations I or II. Assume that $P'$ arises from Operation II, $e=u_iu_j$, $u_i\in V(P')$ and $u_j\notin V(P')$. Then $P'$ can be obtained via Operation II from the path constructed by replacing $u_{i-1}$ or $u_{i+1}$ with $u_j$, and such a path always exists in $G$ by our assumption.

Finally, combining the above arguments, $G$ contains at least $\frac{(n-4-m)N_{x,y}^\ell(e)}{2}$ $x$-$y$ paths of $\ell$ vertices not containing $e$. It follows that $N_{x,y}^\ell-N_{x,y}^\ell(e)\ge \frac{(n-4-m)N_{x,y}^\ell(e)}{2}$, and thus $N_{x,y}^\ell(e)\le \frac{2N_{x,y}^\ell}{n-2-m}$.

This completes the proof.
\end{proof}

We define $\omega(e)=|\{i\in[n-1]:e\notin E(G_i)\}|$ for each $e\in E(G)$ and $\omega(P)=\sum\limits_{e\in E(P)}\omega(e)$ for any $P\subseteq G$.
Then $\omega(e)\ge 0$ for each $e\in E(G)$, and
\begin{equation}\label{4}
\begin{aligned}
\sum_{e\in E(G)}\omega(e)
&=\sum_{i=1}^{n-1}|E(G)\setminus E(G_i)|=\sum_{i=1}^{n-1}|E(K_{n})\setminus(E(\overline{G})\cup E(G_i))|\\
&=\sum_{i=1}^{n-1}|E(\overline{G_i})\setminus E(\overline{G})|
\le (n-1)(n-3-m).
\end{aligned}
\end{equation}

\begin{lemma}\label{lem2-2}
If $P\subseteq G$ is a path that is not rainbow in $\mathbf{G}$, then $\omega(P)\ge 2(n-2)$.
\end{lemma}

\begin{proof}
We construct a bipartite graph $B$ with bipartition $(E(P),[n-1])$ such that $V(B)=E(P)\cup [n-1]$ and $fi\in E(B)$ if and only if $f\in E(G_i)$, where $f\in E(P)$ and $i\in[n-1]$. It immediately follows from $E(P)\subseteq E(G)$ that $d_B(f)\ge 1$ for any $f\in E(P)$.
Clearly, a matching in $B$ which covers all vertices in $E(P)$ corresponds to a rainbow coloring of $P$.

Since $P$ is not rainbow in $\mathbf{G}$, $B$ has no such matching that covers all vertices in $E(P)$. By Theorem \ref{thm2-1}, there exists a nonempty set $S\subseteq E(P)$ such that $|N_B(S)|\le |S|-1$. Clearly, $|N_B(S)|\ge 1$ since $d_B(f)\ge 1$ for any $f\in E(P)$. Thus $2\le |S|\le e(P)\le n-1$.

Let $Q=[n-1]\setminus N_B(S)$. Then $|Q|\ge n-|S|\ge 1$.
For each $f\in S\subseteq E(P)$ and each $i\in Q$, we have $fi\notin E(B)$, and thus $f\notin E(G_i)$ and $S\subseteq E(\overline{G_i})$. It follows that $\omega(f)\ge |Q|$ and $|S|\le e(\overline{G_i})\le n-3$.
Therefore,
\[\omega(P)\ge \sum\limits_{f\in S}\omega(f)\ge |S||Q|\ge |S|(n-|S|)\ge 2(n-2)\]
since $2\le |S|\le n-3$ and $|S|(n-|S|)-2(n-2)=(|S|-2)(n-|S|-2)\ge 0$.
\end{proof}

\begin{lemma}\label{lem2-3}
$G$ is panconnected if and only if $\mathbf{G}$ is rainbow panconnected.
\end{lemma}

\begin{proof}
If $\mathbf{G}$ is rainbow panconnected, then $G$ is Hamiltonian connected. Since $e(G)\ge \binom{n-1}{2}+2$, by Theorem \ref{thm1-8}, $G$ is panconnected.

If $G$ is panconnected, by the proof of Theorem \ref{thm1-8}, there is an $x$-$y$ path of $\ell$ vertices in $G$ for every pair of distinct vertices $x,y\in V$ and every integer $\ell\in[3,n]$ since $e(G)\ge \binom{n-1}{2}+2$.
This implies $|\mathcal{P}_{x,y}^\ell(G)|=N_{x,y}^\ell>0$.

By Lemma \ref{lem2-1} and \eqref{4}, we have
\begin{equation}\label{5}
\begin{aligned}
\frac{1}{N_{x,y}^\ell}\sum_{P\in\mathcal{P}_{x,y}^\ell(G)}\omega(P)
&=\sum_{e\in E(G)}\frac{N_{x,y}^\ell(e)}{N_{x,y}^\ell}\omega(e)
\le \frac{2}{n-2-m}\sum_{e\in E(G)}\omega(e)\\
&\le \frac{2(n-1)(n-3-m)}{n-2-m}
=2(n-2)-\frac{2(m+1)}{n-2-m}
<2(n-2).
\end{aligned}
\end{equation}
By \eqref{5}, there exists a path $P^*\in \mathcal{P}_{x,y}^\ell(G)$ such that $\omega(P^*)<2(n-2)$. It follows from Lemma \ref{lem2-2} that $P^*$ is a rainbow path in $\mathbf{G}$.

Therefore, for every pair of distinct vertices $x,y\in V$ and every integer $\ell\in[3,n]$, there is a rainbow $x$-$y$ path of $\ell$ vertices in $\mathbf{G}$. Note that $xy$ is a rainbow path of two vertices in $\mathbf{G}$ if $xy\in E(G)$. Thus $\mathbf{G}$ is rainbow panconnected.
\end{proof}

We now give the proof of Theorem \ref{thm1-10}.

\begin{proof}[\noindent\textbf{Proof of Theorem \ref{thm1-10}}]
Since $G=\bigcup\limits_{i=1}^{n-1} G_i$, $e(G)\ge e(G_i)\ge\binom{n-1}{2}+2$. By Theorem \ref{thm1-9}, $G$ is panconnected unless $G\cong K_2\vee (K_{n-3}\cup K_1)$ with $n\ge 4$ or $G\cong K_3\vee 3K_1$.

If $G$ is panconnected, then $\mathbf{G}$ is rainbow panconnected by Lemma \ref{lem2-3}. Thus (i) holds.

If $G\cong K_2\vee (K_{n-3}\cup K_1)$ with $n\ge 4$ or $G\cong K_3\vee 3K_1$, then $e(G)=\binom{n-1}{2}+2$. Since $G_i\subseteq G$ and $e(G_i)\ge \binom{n-1}{2}+2$, we have $G_i=G$ for each $i\in [n-1]$, which implies that $G_1=G_2=\dots=G_{n-1}\cong K_2\vee (K_{n-3}\cup K_1)$ with $n\ge 4$, or $G_1=G_2=\dots=G_{5}\cong K_3\vee 3K_1$ with $n=6$. Thus (ii) or (iii) holds.

Therefore, the proof of Theorem \ref{thm1-10} is completed.
\end{proof}

\section{Conclusion and further research problems}
In this paper, we give edge-size and spectral conditions to guarantee that graph collections are rainbow panconnected and rainbow Hamiltonian connected. Our results generalize the classical results for graphs to graph collections.

In 2020, Joos and Kim proposed the following problem.
\begin{problem}[\upshape\cite{Joos}]\label{prob1-1}
Let $H$ be a graph with $m$ edges and $\mathbf{G}=\{G_1,\dots,G_s\}$ be a collection of not necessarily distinct graphs on the same vertex set $V$, where $m\leq s$. Which properties imposed on $\mathbf{G}$ yield a rainbow copy of $H$?
\end{problem}

Focusing on Problem \ref{prob1-1}, there has been a great deal of work done on it. Scholars have imposed a variety of constraints on graph collections, including Dirac-type conditions \cite{Bradshaw,Cheng2023,Cheng2026,Cheng,Hu,Joos,Li2023,Li2024,Ma,MaandZhang,Sun}, Ore-type conditions \cite{Li2023,LiandWang,LiandLuo,LiuandChen}, edge-size conditions \cite{Aharoni,Liu,You,You2026,Zhangandyou,Zhang}, spectral conditions \cite{Chen,Chen2026,Guo,Guo2026,He,He2026,You,You2026,Zhang2026,Zhang} and so on.

The rainbow panconnectivity and rainbow Hamiltonian connectivity for graph collections under Dirac-type conditions have been studied, see \cite{Li2023,MaandZhang,Sun}. In this paper, we present results under edge-size and spectral conditions. It is natural to consider Ore-type conditions.

Let $\sigma_2(G)=\min\{d_{G}(u)+d_{G}(v): u,v\in V(G),\, uv\notin E(G)\}$ denote the \emph{minimum degree sum} of any pair of nonadjacent vertices in $G$. Ore \cite{Ore1963} and Williamson \cite{Williamson} established minimum degree sum conditions (known as Ore-type conditions) on nonadjacent vertices for a graph to be Hamiltonian connected and panconnected, respectively.

\begin{theorem}\label{thm3-1}
Let $G$ be a graph of order $n$.
\begin{enumerate}[label=(\roman*), font=\upshape, itemsep=2pt, align=left, leftmargin=1em]
 \item \upshape\cite{Ore1963} If $n\ge 2$ and $\sigma_2(G)\ge n+1$, then $G$ is Hamiltonian connected.
 \item \upshape\cite{Williamson} If $n\ge 4$ and $\sigma_2(G)\ge \frac{3n-2}{2}$, then $G$ is panconnected.
\end{enumerate}
\end{theorem}

It is also interesting to generalize Theorem \ref{thm3-1} to graph collections and obtain its rainbow version.
\section*{Funding}
This work is supported by the National Natural Science Foundation of China (Grant Nos. 12371347, 12271337).

\section*{Declarations}
\noindent\textbf{Conflict of interest} The authors declare that they have no known competing financial interests or personal relationships that could have appeared to influence the work reported in this paper.\\
\textbf{Data availability} No data was used for the research described in the article.

\end{spacing}
\end{document}